\documentclass[11pt]{amsproc}
\usepackage[a4paper,margin=1in]{geometry}
\usepackage{amsmath,amssymb,amsthm,dsfont}
\usepackage{float}
\usepackage{hyperref}
\usepackage{booktabs} 

\newcommand{\GGbound}{B}

\newtheorem{thm}{Theorem}

\newtheorem{cor}{Corollary}

\newtheorem{qn}{Question}

\newtheorem{theorem}{Theorem}[section]
\newtheorem{lemma}[theorem]{Lemma}

\newtheorem{corollary}[theorem]{Corollary}

\newtheorem{remark}[theorem]{Remark}

\newtheorem{notation}{Notation}

\DeclareMathOperator{\Aut}{Aut}
\DeclareMathOperator{\Inn}{Inn}
\DeclareMathOperator{\Out}{Out}

\DeclareMathOperator{\Irr}{Irr}
\DeclareMathOperator{\St}{St}
\DeclareMathOperator{\PGL}{PGL}
\DeclareMathOperator{\PSL}{PSL}
\DeclareMathOperator{\SL}{SL}
\DeclareMathOperator{\GL}{GL}
\DeclareMathOperator{\Sym}{Sym}
\DeclareMathOperator{\RR}{\mathbb{R}}
\DeclareMathOperator{\QQ}{\mathbb{Q}}

\newcommand{\CC}{\mathbb{C}}
\newcommand{\FF}{\mathbb{F}}

\begin{document}

\title{Multiplicity-free tensor squares of finite groups}

\author{Velmurugan S}
\address{Indian Institute of Science, Bangalore}
\email{velmurugan.math@gmail.com}

\date{\today}

\begin{abstract}
    We investigate finite groups under multiplicity-freeness conditions on tensor squares of irreducible representations.
    We prove that a finite group is solvable if the tensor square of every irreducible complex representation realizable over $\RR$ is multiplicity-free.
    If this condition is imposed only on irreducible representations realizable over $\QQ$, we show that every non-abelian composition factor is isomorphic to $\PSL_2(q)$ for some prime power $q \geq 4$.
    Moreover, the non-abelian simple groups satisfying the rational realizability condition are precisely $\PSL_2(2^f)$, where $f \geq 3$ is odd.
    For groups of odd order, we show that no non-linear irreducible representation has a multiplicity-free tensor square.
    We also show that if the tensor square of every irreducible representation of a finite $2$-group is multiplicity-free, then every factor of its lower central series, with the possible exception of the first, is elementary abelian.
\end{abstract}
\maketitle
\section{Introduction}
Motivated by questions in quantum mechanics, Wigner~\cite{Wigner_residually_simple_1941} introduced the notion of a \emph{simply reducible} (SR) group.
A finite group $G$ is called \emph{simply reducible} (SR) if every element of $G$ is conjugate to its inverse and the tensor product of any two irreducible representations of $G$ is a sum of inequivalent irreducible representations.
Equivalently, a finite group $G$ is SR if and only if every irreducible character $\chi \in \Irr(G)$ is real-valued and the tensor product of any two irreducible characters of $G$ is a sum of distinct irreducible characters.
He also gave a characterization of all finite SR groups in terms of the number of square roots and centralizer sizes of their elements.
Mackey~\cite[Theorem 2]{Mackey_multiplicity_free_1958} subsequently obtained another characterization of SR groups.
Namely, $G$ is SR if and only if for every $x,y \in G$, there exists $g \in G$ such that $gxg^{-1} = x^{-1}$ and $gyg^{-1} = y^{-1}$.
In Problem 11.94 of the Kourovka Notebook~\cite{Kourovka_notebook}, S. P. Strunkov asked for a description of simply reducible groups and, in particular, whether every simply reducible group is solvable.
\subsection{Motivation and the questions}
It is natural to ask what happens when one relaxes the conditions in the definition of SR groups.
Throughout this article, $G$ denotes a finite group and $\Irr(G)$ denotes the set of complex irreducible characters of $G$.

First, dropping the self-duality assumption leads to the following question.
\begin{qn}\label{qn:mult_free}
Characterize finite groups $G$ such that $\chi \psi$ is multiplicity-free for every $\chi, \psi \in \Irr(G)$.
\end{qn}
We call such groups \emph{multiplicity-free} (\emph{MF}) groups.
A natural weakening of the above question is to consider only tensor squares of irreducible characters.
This question was posed by Saxl in Problem 9.56 of the Kourovka Notebook~\cite{Kourovka_notebook}.
\begin{qn}\label{qn:mult_free_squares}
Characterize finite groups $G$ such that $\chi^2$ is multiplicity-free for every $\chi \in \Irr(G)$.
\end{qn}
Following Kazarin and Yanishevskii~\cite{Kazarin_Yanishevskii_2007}, we call such groups \emph{almost simply reducible} (\emph{ASR}).
Thus, in particular, every SR group is ASR.
Another natural and important specialization of Question~\ref{qn:mult_free} arises by considering tensor products of irreducible representations with their duals.
\begin{qn}\label{qn:mult_free_duals}
Characterize finite groups $G$ such that $\chi \bar\chi$ is multiplicity-free for every $\chi \in \Irr(G)$.
\end{qn}
Observe that $\chi^2 = \chi \bar\chi$ precisely when $\chi$ is real-valued, or equivalently, the corresponding irreducible representation is self-dual.
This suggests the following common weakening of the conditions in Questions~\ref{qn:mult_free_squares} and~\ref{qn:mult_free_duals}.
\begin{qn}\label{qn:mult_free_real_squares}
Characterize finite groups $G$ such that $\chi^2$ is multiplicity-free for every real-valued $\chi \in \Irr(G)$.
\end{qn}
Recall that a self-dual irreducible representation admits a non-degenerate invariant bilinear form, which is either symmetric or alternating.
The former occurs precisely when the representation is realizable over $\RR$.
\begin{qn}\label{qn:mult_free_real_squares_real}
Characterize finite groups $G$ such that $\chi^2$ is multiplicity-free for every $\chi \in \Irr(G)$ realizable over $\RR$.
\end{qn}
Having imposed the condition on the field of realization, we may further restrict our attention to irreducible representations realizable over $\QQ$.
\begin{qn}\label{qn:mult_free_real_squares_rational}
Characterize finite groups $G$ such that $\chi^2$ is multiplicity-free for every $\chi \in \Irr(G)$ realizable over $\QQ$.
\end{qn}
Our ultimate objective is to obtain group-theoretic characterizations of the groups satisfying these conditions, in the spirit of the characterizations of Wigner and Mackey.

\subsection{Main results}
As a first step towards answering these questions, we investigate the extent to which multiplicity-freeness of tensor squares of irreducible characters forces the group to be solvable.

We begin with the weakest of the above hypotheses.
\begin{thm}\label{thm:main1}
    Let $G$ be a finite group such that $\chi^2$ is multiplicity-free for every $\chi \in \Irr(G)$ realizable over $\QQ$. 
    Then every non-abelian composition factor of $G$ is isomorphic to $\PSL_2(q)$ for some prime power $q \geq 4$.
    
    Furthermore, a non-abelian finite simple group $G$ satisfies the above hypothesis if and only if $G \cong \PSL_2(2^f)$ for some odd integer $f \geq 3$.
\end{thm}
The exception in Theorem~\ref{thm:main1} is necessary.
For example, the group $\PSL_2(8)$ has precisely three irreducible representations realizable over $\QQ$, of degrees $1$, $7$, and $8$, and the tensor squares of all three are multiplicity-free.
On the other hand, all three irreducible representations of degree $9$ are realizable over $\RR$ and none of their tensor squares are multiplicity-free.

Our next result shows that enlarging the family of representations under consideration to those realizable over $\RR$ eliminates this obstruction entirely.
Recall that an irreducible representation of $G$ is realizable over $\RR$ if and only if its Frobenius--Schur indicator is $+1$.
\begin{thm}\label{thm:main2}
    Let $G$ be a finite group such that $\chi^2$ is multiplicity-free for every $\chi \in \Irr(G)$ with Frobenius--Schur indicator $+1$.
    Then $G$ is solvable.
\end{thm}
Equivalently, every finite non-solvable group has an irreducible representation which is realizable over $\RR$ and whose tensor square contains an irreducible constituent with multiplicity greater than one.

As an immediate consequence of Theorem~\ref{thm:main2}, we obtain the following unified solvability criterion.
\begin{cor}
    Let $G$ be a finite group satisfying any one of the following conditions.
    \begin{enumerate}
        \item $\chi \psi$ is multiplicity-free for every $\chi, \psi \in \Irr(G)$.
        \item $\chi^2$ is multiplicity-free for every $\chi \in \Irr(G)$.
        \item $\chi \bar\chi$ is multiplicity-free for every $\chi \in \Irr(G)$.
        \item $\chi^2$ is multiplicity-free for every real-valued $\chi \in \Irr(G)$.
    \end{enumerate}
    Then $G$ is solvable.
\end{cor}
In particular, we recover the solvability of finite ASR groups and hence of SR groups.
Kazarin and Yanishevskii~\cite[Theorem 1]{Kazarin_Yanishevskii_2007} proved that a finite ASR group is solvable provided none of its composition factors is isomorphic to $A_5$ or $A_6$.
Subsequently, Kazarin and Chankov~\cite{Kazarin_Chankov_2010} established the solvability of all ASR groups, thereby answering the solvability question of Strunkov in the affirmative.

Having established the solvability of finite groups satisfying any of the conditions in Questions~\ref{qn:mult_free}--\ref{qn:mult_free_real_squares_real}, we turn our attention to the structure of these solvable groups.

We begin with groups of odd order.
In this case, we obtain a complete characterization at the level of individual irreducible characters.
\begin{thm}\label{thm:odd_order}
    Let $G$ be a finite group of odd order and $\chi \in \Irr(G)$.
    Then $\chi^2$ is multiplicity-free if and only if $\chi(1) = 1$.
\end{thm}
As a consequence, we obtain the commutativity criterion of Kazarin and Chankov~\cite[Theorem 1]{Kazarin_Chankov_2009_odd_order}.
\begin{cor}
A finite group of odd order is ASR if and only if it is abelian.
\end{cor}
An immediate consequence of Theorem~\ref{thm:odd_order} for finite nilpotent groups is summarized below.
\begin{cor}
    Let $G = P \times Q$ be a finite nilpotent group, where $P$ is its Sylow $2$-subgroup and $Q$ is its Hall subgroup of odd order.
    Then the following hold.
    \begin{enumerate}
        \item $G$ satisfies the condition in Question~\ref{qn:mult_free} if and only if $P$ satisfies the same condition and $Q$ is abelian.
        \item $G$ is ASR if and only if $P$ is ASR and $Q$ is abelian.
        \item $G$ is SR if and only if $P$ is SR and $Q$ is trivial.
        \item For each of Questions~\ref{qn:mult_free_real_squares}--\ref{qn:mult_free_real_squares_rational}, $G$ satisfies the corresponding condition if and only if $P$ satisfies the same condition.
        \item $G$ satisfies the condition in Question~\ref{qn:mult_free_duals} if and only if both $P$ and $Q$ satisfy the same condition.
    \end{enumerate}
\end{cor}
Theorem~\ref{thm:odd_order} also reduces the study of finite nilpotent groups satisfying the conditions in Questions~\ref{qn:mult_free} and~\ref{qn:mult_free_squares} to that of finite $2$-groups.
We are therefore led to investigate the structure of $2$-groups satisfying these conditions.
We conclude with the following necessary condition for a $2$-group to be ASR.
\begin{thm}\label{thm:main_solvable}
    Let $G$ be a finite ASR $2$-group.
    Then every factor of the lower central series of $G$, with the possible exception of the first factor $G/[G,G]$, is elementary abelian.
\end{thm}
\section{Preliminary results}
In this section, we collect some elementary results from character theory that will be used in the proofs of Theorems~\ref{thm:main1} and~\ref{thm:main2}.
We first introduce some notation.
\begin{notation}
    For a finite group $G$, let $k(G)$ denote the number of conjugacy classes of $G$ and put $S(G) = \sum_{\chi \in \Irr(G)} \chi(1)$, the sum of the degrees of all irreducible characters of $G$.
    For a character $\chi$ of $G$, let us define the length $\ell_G(\chi)$ of $\chi$ to be the number of irreducible constituents of $\chi$, counting multiplicities.
    We use the convention that ${}^2 F_4(2)'$ is not a simple group of Lie type.
    We say a character $\chi$ of $G$ is realizable over a field $\FF$ if the representation affording $\chi$ is realizable over $\FF$.
\end{notation}

\begin{lemma}\label{lemma:induction_bound}
    Let $H \leq G$ and $\chi$ be a character of $H$.
    Then 
    $$\ell_H(\chi) \leq \ell_G(\chi \uparrow_H^G) \leq |G:H| \ell_H(\chi)\qquad \text{and} \qquad S(H) \leq S(G) \leq |G:H| S(H).$$
\end{lemma}
\begin{proof}
    Since $(\chi + \psi) \uparrow_H^G = \chi \uparrow_H^G + \psi \uparrow_H^G$ for any two characters $\chi, \psi$ of $H$, we see that $\ell_G(\chi \uparrow_H^G) \geq \ell_H(\chi)$.
    If $\chi \in \Irr(H)$, then Frobenius reciprocity implies that $\chi(1) \leq \psi(1)$ for every irreducible constituent $\psi$ of $\chi \uparrow_H^G$.
    Since $\chi \uparrow_H^G (1) = |G:H| \chi(1)$, we obtain that there can be at most $|G:H|$ irreducible constituents of $\chi \uparrow_H^G$, counting multiplicities, i.e., $\ell_G(\chi \uparrow_H^G) \leq |G:H| $.
    Using the additivity of induction, we obtain $\ell_G(\chi \uparrow_H^G) \leq |G:H| \ell_H(\chi)$ for any character $\chi$ of $H$.

    Since every irreducible character of $H$ is a constituent of the restriction of some irreducible character of $G$, we have $\sum_{\psi \in \Irr(G)} \psi \downarrow^G_H \geq \sum_{\chi \in \Irr(H)} \chi$, and hence $S(H) \leq S(G)$.
    The last inequality follows by comparing degrees in $\sum_{\chi \in \Irr(H)} \chi \uparrow_H^G \geq \sum_{\psi \in \Irr(G)} \psi$, since $\chi \uparrow_H^G (1) = |G:H| \chi(1)$.
\end{proof}
We will use the following degree criterion.
\begin{lemma}\label{lemma:existence_of_non_mf_characters}
    If $\chi \in \Irr(G)$ with $\chi(1)^2 > S(G)$, then $\chi^2$ is not multiplicity-free.
\end{lemma}
\begin{proof}
    If $\chi^2$ were multiplicity-free, then $\chi^2 = \sum_{\psi \in \Irr(G)} m_\psi \psi $ with $m_\psi \leq 1$ for all $\psi \in \Irr(G)$.
    Comparing the degrees of both sides, we get $\chi(1)^2 \leq S(G)$, a contradiction.
\end{proof}
The following is a well-known result in character theory.
\begin{lemma}\label{lemma:induction_from_rational_or_real}
    Let $H \leq G$ be finite groups and $\chi \in \Irr(H)$ be realizable over $\FF$, where $\FF \subseteq \mathbb{C}$ is a subfield.
    Then $\chi \uparrow_H^G$ is realizable over $\FF$.
\end{lemma}
\begin{proof}
    Let $V$ be a $\FF[H]$-module affording $\chi$.
    Then the induced module $V \uparrow_H^G = \FF[G] \otimes_{\FF[H]} V$ is realizable over $\FF$ and affords the character $\chi \uparrow_H^G$.
\end{proof}
The following criterion for realizability over $\QQ$ will also be useful.
\begin{lemma}\label{lemma:rational_odd_degree}
    Every rational-valued irreducible character of $G$ having odd degree is realizable over $\QQ$.
\end{lemma}
\begin{proof}
    By the Brauer--Speiser theorem~\cite[p.~171]{Isaacs_I_Martin_book}, we have $m_{\QQ}(\chi)\leq 2$.
    Since $\chi(1)$ is odd and $m_{\QQ}(\chi)$ divides $\chi(1)$ by~\cite[Corollary~10.2(h)]{Isaacs_I_Martin_book}, we obtain $m_{\QQ}(\chi)=1$. As $\chi$ is rational-valued, the result follows from~\cite[Corollary~10.2(d),(h)]{Isaacs_I_Martin_book}.
\end{proof}
We conclude the section with the following lemma.
\begin{lemma}\label{lemma:faithful_on_simple_normal_subgroup}
Let $G$ be a non-abelian simple normal subgroup of a finite group $H$ such that $H/G$ is abelian.
Then every non-linear irreducible character $\chi$ of $H$ is faithful on $G$.
\end{lemma}
\begin{proof}
    Let $\rho : H \to \GL(V)$ be an irreducible complex representation of $H$ affording $\chi$.
    Suppose that $\ker(\rho) \cap G \neq 1$.
    Since $G$ is simple and $\ker(\rho) \cap G$ is normal in $G$, we have $\ker(\rho) \cap G = G$.
    Hence, $G \leq \ker(\rho)$ and $\rho$ factors through $H/G$.
    Since $H/G$ is abelian, $\rho$ is one-dimensional, and hence $\chi$ is linear.   
\end{proof}

\section{Tensor squares in almost simple groups}
In this section, we establish the results on almost simple groups needed for the proofs of Theorems~\ref{thm:main1} and~\ref{thm:main2}.
Recall that a finite group $G$ is called \emph{almost simple} if there exists a non-abelian finite simple group $T$ such that $T \leq G \leq \Aut(T)$.
The following lemma is fundamental to both proofs, and this is where our approach differs from that of Kazarin and Yanishevskii~\cite{Kazarin_Yanishevskii_2007}.
\begin{lemma}\label{lemma:gelfand_graev_number}
    Let $G$ be a finite simple group of Lie type of absolute rank $n$ with field parameter $q$. Then every Gelfand--Graev character $\Gamma_G$ is multiplicity-free and the number $\ell_G(\Gamma_G)$ of irreducible constituents of $\Gamma_G$ is at most $B(G)$, where $B(G) = \begin{cases}
        q  & \text{if } G \in\{ {}^2B_2(q), {}^2G_2(q)\}, \\
        q^2 & \text{if } G = {}^2F_4(q), \\
        q^n & \text{otherwise.}
    \end{cases}
    $
\end{lemma}
\begin{proof}
Let $q = p^f$ for some prime $p$ and positive integer $f$.
By~\cite[Classification 4.3.6]{Digne_Michel_2020}, there exists a simply connected simple algebraic group $\mathbf{S}$ of rank $n$ over $\overline \FF_p$ and a Steinberg endomorphism $F$ such that $G = \mathbf{S}^F / Z(\mathbf{S}^F)$.
Let $\mathbf{H} = \mathbf{S} / Z(\mathbf{S})$ be the corresponding adjoint algebraic group and let $\pi: \mathbf{S} \to \mathbf{H}$ be the canonical projection.
Then $\mathbf{H}$ is a simple algebraic group of rank $n$ with trivial center.
Since $Z(\mathbf{S})$ is $F$-stable, $F$ induces a Steinberg endomorphism on $\mathbf{H}$, again denoted by $F$.
Set $H = \mathbf{H}^F$.
Using~\cite[Lemma 4.3.5]{Digne_Michel_2020}, we get the following exact sequence of groups:
\begin{displaymath}
    1 \to Z(\mathbf{S})^F \to \mathbf{S}^F \to \mathbf{H}^F \to Z(\mathbf{S})/(F-1)Z(\mathbf{S}) \to 1,
\end{displaymath}
where $(F-1)Z(\mathbf{S}) = \{z^{-1} F(z) \mid z \in Z(\mathbf{S})\}$.
By~\cite[Proposition 3.6.8]{Carter_1985}, we have $Z(\mathbf{S}^F) = Z(\mathbf{S})^F$.
Thus, the exact sequence implies that $G = \mathbf{S}^F / Z(\mathbf{S}^F)$ is a normal subgroup of $H$ and $H/G \cong Z(\mathbf{S})/(F-1)Z(\mathbf{S})$.
Since $Z(\mathbf{S})$ consists of semisimple elements, in particular, $p$-regular elements, we have that $|Z(\mathbf{S})|$ is coprime to $p$.
Hence, $|H|/|G| = |Z(\mathbf{S})/(F-1)Z(\mathbf{S})|$ is coprime to $p$.
Therefore, every Sylow $p$-subgroup of $H$ is a Sylow $p$-subgroup of $G$.

Let $\mathbf{B}$ be an $F$-stable Borel subgroup of $\mathbf{S}$ containing an $F$-stable maximal torus $\mathbf{T}$, and let $\mathbf{U}$ be the unipotent radical of $\mathbf{B}$.
Then $\overline{\mathbf{U}} = \pi(\mathbf{U})$ is the unipotent radical of the Borel subgroup $\pi(\mathbf{B})$ of $\mathbf{H}$.
By~\cite[Proposition 4.4.1(iv)]{Digne_Michel_2020}, $P:= \overline{\mathbf{U}}^F$ is a Sylow $p$-subgroup of $H$, hence of $G$.

Since $Z(\mathbf{S})$ consists of semisimple elements, $\mathbf{U} \cap Z(\mathbf{S}) = 1$.
Moreover, the central isogeny $\pi$ induces an $F$-equivariant isomorphism of $\mathbf{U}$ onto $\overline{\mathbf{U}}$, identifying the corresponding root subgroups.
In particular, $\mathbf{U}^F \cong \pi(\mathbf{U}^F) = \overline{\mathbf{U}}^F = P$.

Let $\Gamma_G = \lambda \uparrow_{P}^{G}$ be a Gelfand--Graev character of $G$, where $\lambda$ is a linear character of $P$ whose pullback to $\mathbf{U}^F$ is non-degenerate.
Since $\pi$ identifies the root subgroups and commutes with $F$, it also identifies the factors corresponding
to the $F$-orbits of simple roots in the respective quotients $\mathbf{U}^F/[\mathbf{U},\mathbf{U}]^F$ and $\overline{\mathbf{U}}^F/ [\overline{\mathbf{U}},\overline{\mathbf{U}}]^F.$
Thus, $\lambda$ is a non-degenerate linear character of $\overline{\mathbf{U}}^F$ by~\cite[Definition 12.3.1]{Digne_Michel_2020}.
Consequently, $\lambda \uparrow_{P}^{H}$ is a Gelfand--Graev character of $H$.
By transitivity of induction, we have $\Gamma_H = \Gamma_G \uparrow_{G}^{H}$.

Since $Z(\mathbf{H})$ is trivial, and hence connected, $\Gamma_H$ is multiplicity-free by~\cite[Theorem 8.1.3]{Carter_1985}.
It follows that $\Gamma_G$ is multiplicity-free.
Let $q_0$ denote Carter's Frobenius parameter.
By Lemma~\ref{lemma:induction_bound}
and~\cite[Proposition~8.3.1]{Carter_1985}, we obtain
\begin{align*}
    \ell_G(\Gamma_G)
    \leq \ell_H(\Gamma_H)
    =\langle\Gamma_H,\Gamma_H\rangle_H
    =|Z(\mathbf{H})^F|q_0^n
    =q_0^n.
\end{align*}
Since $q_0=q^{1/2}$ for the Suzuki and Ree groups and $q_0=q$ otherwise, we have $\ell_G(\Gamma_G) \leq B(G)$.
This completes the proof.
\end{proof}
Using Lemmas~\ref{lemma:induction_bound} and~\ref{lemma:gelfand_graev_number}, we obtain the following corollary.
\begin{corollary}\label{corollary:induced_gelfand_graev_bound}
    Let $G$ be a finite simple group of Lie type over $\mathbb{F}_q$ of rank $n$. 
    Then $$\ell_{\Aut(G)}(\Gamma_G \uparrow_G^{\Aut(G)}) \leq B(G) \, |\Out(G)|.$$
\end{corollary}

\begin{lemma}\label{lemma:key_inequality}
    Let $G$ be a simple group of Lie type with field parameter $q = p^f$, where $p$ is a prime.
    Then $B(G) \,|\Out(G)|  < |G|_p$ except when $G$ is one of the following:
    \begin{enumerate}
        \item $A_1(q)$,
        \item $A_2(q)$ and $q \in \{2,4,16\}$,
        \item ${}^2A_2(q)$ and $q \in \{4,5,8\}$.
    \end{enumerate}
\end{lemma}
\begin{proof}
    A straightforward check using Table~\ref{table:outer_automorphism_groups} yields the result, where the table is obtained from~\cite{Conway_Curtis_Norton_Parker_Wilson_ATLAS} which contains the cardinalities of all outer automorphism groups of finite simple groups of Lie type and the $p$-part of the order of the group, where $q = p^f$ is a power of a prime $p$.
\end{proof}

\begin{table}[htbp]
\centering
\small
\renewcommand{\arraystretch}{1.16}
\begin{tabular}{@{}llccc@{}}
\toprule
Group $G$                  & Conditions                                         & $|\Out(G)|$                   & $\GGbound(G)$         & $|G|_p$               \\
\midrule
 $A_1(q)$                  & $q\geq4$                                            & $    f (2,q-1)$              & $q$                   & $q$ \\
 $A_n(q)$                  & $n\geq2$                                       & $2f    (n+1,q-1)$           & $q^n$                 & $q^{n(n+1)/2}$        \\
 ${}^2A_n(q)$              & $n\geq2,\ (n,q)\ne(2,2)$                         & $2f    (n+1,q+1)$           & $q^n$                 & $q^{n(n+1)/2}$        \\
\addlinespace[3pt]
 $B_2(q)$                 & $ q\geq 3$                                  & $2f$                        & $q^2$                 & $q^4$                 \\
 $B_n(q)$                 & $n\geq3$                                        & $f    (2,q-1)$              & $q^n$                 & $q^{n^2}$             \\
 $C_n(q)$                 & $n\geq3$                                        & $f    (2,q-1)$              & $q^n$                 & $q^{n^2}$             \\
 $D_4(q)$                 &                                                 & $6f    (2,q-1)^2$           & $q^4$                 & $q^{12}$              \\
 $D_n(q)$                 & $n\geq5$                                        & $2f    (4,q^n-1)$           & $q^n$                 & $q^{n(n-1)}$           \\
 ${}^2D_n(q)$             & $n\geq4$                                        & $2f    (4,q^n+1)$           & $q^n$                 & $q^{n(n-1)}$           \\
\addlinespace[3pt]
 $E_6(q)$                 &                                                 & $2f    (3,q-1)$             & $q^6$                 & $q^{36}$              \\
 ${}^2E_6(q)$             &                                                 & $2f    (3,q+1)$             & $q^6$                 & $q^{36}$              \\
 $E_7(q)$                 &                                                 & $f    (2,q-1)$              & $q^7$                 & $q^{63}$              \\
 $E_8(q)$                 &                                                 & $f$                         & $q^8$                 & $q^{120}$             \\
 $F_4(q)$                 & $p=2$                                           & $2f$                        & $q^4$                 & $q^{24}$              \\
 $F_4(q)$                 & $p\ne2$                                         & $f$                        & $q^4$                 & $q^{24}$             \\
 $G_2(q)$                 & $p=3$                                           & $2f$                        & $q^2$                 & $q^6$                \\
 $G_2(q)$                 & $p\ne3,\ q\geq3$                                & $f$                         & $q^2$                 & $q^6$                \\
 ${}^3D_4(q)$             &                                                 & $3f$                        & $q^4$                 & $q^{12}$              \\
\addlinespace[3pt]
 ${}^2B_2(q)$             & $p=2,\ f\geq3$ odd                              & $f$                         & $q$                   & $q^2$                 \\
 ${}^2G_2(q)$             & $p=3,\ f\geq3$ odd                              & $f$                         & $q$                   & $q^3$                 \\
 ${}^2F_4(q)$             & $p=2,\ f\geq3$ odd                              & $f$                         & $q^2$                 & $q^{12}$             \\
\bottomrule
\end{tabular}
\caption{Uniformly \(q=p^f\) in every row, differing from the convention of \cite{Conway_Curtis_Norton_Parker_Wilson_ATLAS}. Outer automorphism orders and
defining-characteristic parts are obtained from
\cite[Tables~5--6, p.~xvi]{Conway_Curtis_Norton_Parker_Wilson_ATLAS}
by converting its row-dependent field exponents to the single convention
\(f=\log_p q\).}
\label{table:outer_automorphism_groups}
\end{table}

We shall first finish the case for the Tits group.
\begin{lemma}\label{lemma:Tits_group}
    Let $G$ be an almost simple group such that ${}^2F_4(2)' \leq G \leq \Aut({}^2F_4(2)')$. 
    Then there exists a faithful irreducible character $\chi \in \Irr(G)$ realizable over $\mathbb{Q}$ such that $\chi^2$ is not multiplicity-free.
\end{lemma}
\begin{proof}
    Since $\Aut({}^2F_4(2)') = {}^2F_4(2)$ and ${}^2F_4(2)'$ has index $2$ in ${}^2F_4(2)$, $G$ is either ${}^2F_4(2)'$ or ${}^2F_4(2)$.
    Using the character table of ${}^2F_4(2)$ in GAP~\cite{GAP-CTBL}, we see that the fourteenth irreducible character $\chi_{14}$ of ${}^2F_4(2)$ has degree $351$ and is rational-valued.
    Thus, by Lemma~\ref{lemma:rational_odd_degree}, $\chi_{14}$ is realizable over $\mathbb{Q}$.
    Once again, using the character table of ${}^2F_4(2)$ in GAP~\cite{GAP-CTBL}, we have $S({}^2F_4(2)) = 19128$.
    Since $\chi_{14}(1)^2 = 351^2 > 19128 = S({}^2F_4(2))$, $\chi_{14}^2$ is not multiplicity-free by Lemma~\ref{lemma:existence_of_non_mf_characters}.

    Since ${}^2F_4(2)'$ has index $2$ in ${}^2F_4(2)$ and $\chi_{14}(1)$ is odd, $\chi_{14} \downarrow_{{}^2F_4(2)'}$ is irreducible.
    As $\chi_{14}$ is realizable over $\mathbb{Q}$ and $\chi_{14}^2$ is not multiplicity-free, the same holds for $\chi_{14} \downarrow_{{}^2F_4(2)'}$.
    Since $\chi_{14}$ is non-linear and $\Aut({}^2F_4(2)') / {}^2F_4(2)'$ is abelian, $\chi_{14}$ is faithful on ${}^2F_4(2)'$ by Lemma~\ref{lemma:faithful_on_simple_normal_subgroup}.
    This completes the proof of the lemma.
\end{proof}
Finally, we recall the following result which follows from~\cite[Theorem B]{Feit_extending_steinberg_1993} of Feit.
\begin{lemma}\label{lem:steinberg_extends}
If $T$ is a finite simple group of Lie type, the Steinberg character $\St$ of $T$ is realizable over $\mathbb{Q}$ and extends to an irreducible character $\widetilde \St$ of $\Aut(T)$ which is also realizable over $\mathbb{Q}$.
\end{lemma}
We now proceed to show that the tensor square of the rational extension of the Steinberg character to $\Aut(T)$ is not multiplicity-free for almost all simple groups of Lie type $T$.

We start with the exceptions listed in Lemma~\ref{lemma:key_inequality}.
\begin{lemma}\label{lemma:steinberg_tensor_square_exceptions_for_small_ranks}
    Let $T$ be one of $\{A_2(2), A_2(4), A_2(16), {}^2A_2(4), {}^2A_2(5), {}^2A_2(8)\}$.
    Then the tensor square of $\widetilde{\St} \in \Irr(\Aut(T))$ is not multiplicity-free.
\end{lemma}
\begin{proof}
    The following triples consist of $T$, $\widetilde{\St}(1)^2$ and $S(\Aut(T))$, computed using GAP~\cite{GAP}:
    \begin{align*}
        &(A_2(2), 2^{6}, 50), \   (A_2(4), 2^{12}, 1964), \   ({}^2A_2(4), 2^{12}, 1544), ({}^2A_2(5), 5^{6}, 3716), \   ({}^2A_2(8), 2^{18}, 42684).
    \end{align*}
    Thus, in all these cases, we have $\widetilde{\St}(1)^2 > S(\Aut(T))$.
    Hence, by Lemma~\ref{lemma:existence_of_non_mf_characters}, we have that the tensor square of $\widetilde{\St}$ is not multiplicity-free in all these cases.

    Now we consider $T = A_2(16)$ separately as it is harder to compute $S(\Aut(T))$ using GAP~\cite{GAP}.
    The Cauchy--Schwarz inequality gives $S(\Aut(T)) \leq |\Out(T)| \ \lfloor \sqrt{k(T)} \sqrt{|T|} \rfloor$.
    Indeed, by Lemma~\ref{lemma:induction_bound}, we have $S(\Aut(T)) \leq |\Out(T)| \, S(T)$ and 
    $$S(T)^2 
    = \Big(\sum_{\chi \in \Irr(T)} 1 \cdot \chi(1)\Big)^2 
    \leq \Big(\sum_{\chi \in \Irr(T)} 1^2\Big) \ \Big(\sum_{\chi \in \Irr(T)} \chi(1)^2\Big) = k(T) \ |T|.$$
    Since $|\Out(T)| = 24$, $k(T) = 94$ and $|T| = 1425715200$, we have 
    $$S(\Aut(T)) \leq 24 \cdot \lfloor \sqrt{94} \sqrt{1425715200} \rfloor = 24 \cdot 366083 = 8785992 < 16^6 = \widetilde{\St}(1)^2.$$
    Hence, by Lemma~\ref{lemma:existence_of_non_mf_characters}, we have that the tensor square of $\widetilde{\St}$ is not multiplicity-free for $T = A_2(16)$.
    This completes the proof of the lemma.
\end{proof}
\begin{theorem}\label{theorem:steinberg_tensor_product}
    Let $T$ be a simple group of Lie type over $\FF_q$ of rank $n$.
    Then the tensor square of $\widetilde \St \in \Irr(\Aut(T))$ is not multiplicity-free except possibly when $T = A_1(q)$.
\end{theorem}
\begin{proof}
    Let $\Gamma_T = \lambda \uparrow_P^T$ be a Gelfand--Graev character of $T$, where $P$ is a Sylow $p$-subgroup of $T$ and $\lambda$ is a linear character of $P$ as in the proof of Lemma~\ref{lemma:gelfand_graev_number}.
    Recall that $\Gamma_T = \sum_{\chi \in \Irr(T)} m_\chi \chi$ with $m_\chi \leq 1$ for all $\chi \in \Irr(T)$ and the number of irreducible constituents of $\Gamma_T$ is at most $B(T)$. 
    By Corollary~\ref{corollary:induced_gelfand_graev_bound}, we obtain that $\Gamma_T \uparrow^{\Aut(T)} = \sum_{\chi \in \Irr(\Aut(T))} m_\chi \chi$ with $\sum_{\chi \in \Irr(\Aut(T))} m_\chi \leq |\Out(T)| \, B(T)$.

    Suppose that $(\widetilde \St)^2$ is multiplicity-free.
    Then 
    \begin{displaymath}
        \langle (\widetilde \St)^2, \lambda \uparrow_P^{\Aut(T)} \rangle_{\Aut(T)} \leq \sum_{\chi \in \Irr(\Aut(T))} m_\chi \leq |\Out(T)| \, B(T).
    \end{displaymath}
    Since $\St$ vanishes on all non-semisimple elements of $T$, it vanishes on all non-trivial elements of $P$.
    Thus, $\widetilde{\St} (g) = 0$ for all non-trivial elements $g \in P$.
    Therefore, using Frobenius reciprocity, we have
    \begin{align*}
        \langle ((\widetilde \St)^2), \lambda \uparrow_P^{\Aut(T)} \rangle_{\Aut(T)} 
        = \langle (\St^2)\downarrow_P, \lambda  \rangle_P  
        = \St(1) = |T|_p.
    \end{align*}
    By Lemma~\ref{lemma:key_inequality}, $|\Out(T)| \, B(T) < \St(1)$ except when $T$ is one of  $A_1(q)$, $A_2(q)$ with $q \in \{2,4,16\}$, and ${}^2A_2(q)$ with $q \in \{4,5,8\}$.
    This contradiction shows that $(\widetilde \St)^2$ is not multiplicity-free except possibly when $T = A_1(q)$, $A_2(q)$ with $q \in \{2,4,16\}$, and ${}^2A_2(q)$ with $q \in \{4,5,8\}$.
    By Lemma~\ref{lemma:steinberg_tensor_square_exceptions_for_small_ranks}, we have that $(\widetilde{\St})^2$ is not multiplicity-free for $T = A_2(q)$ with $q \in \{2,4,16\}$ and ${}^2A_2(q)$ with $q \in \{4,5,8\}$.
    This completes the proof of the theorem.
\end{proof}
\begin{corollary}\label{corollary:steinberg_tensor_square_almost_simple_not_A1}
    Let $G$ be a simple group of Lie type not equal to $A_1(q)$.
    Then every almost simple group $H$ with $G \leq H \leq \Aut(G)$ has an irreducible character $\chi\in \Irr(H)$ realizable over $\mathbb{Q}$ which is faithful on $G$ such that $\chi^2$ is not multiplicity-free.
\end{corollary}
\begin{proof}
    By Lemma~\ref{lem:steinberg_extends}, the Steinberg representation $\St$ of $G$ has a rational extension $\widetilde \St$ to $\Aut(G)$.
    By Theorem~\ref{theorem:steinberg_tensor_product}, there exists an irreducible character $\psi \in \Irr(\Aut(G))$ such that $\langle (\widetilde \St)^2, \psi \rangle_{\Aut(G)} > 1$.
    Taking $\chi = \widetilde \St \downarrow_H$, and $\eta$ an irreducible constituent of $\psi \downarrow_H$, we have that $\langle \chi^2, \eta \rangle_H >1$.
    Since $\chi \downarrow_G = \St$ is irreducible, $\chi$ is irreducible.
    Moreover, $\chi$ is realizable over $\QQ$ and faithful on $G$.
    This completes the proof of the corollary.
\end{proof}
\begin{lemma}\label{lemma:alternating_group}
    Let $G = A_n$ with $n \geq 5$.
    Then for any almost simple group $H$ with $G \leq H \leq \Aut(G)$, there exists an irreducible character $\chi \in \Irr(H)$ realizable over $\QQ$ such that $\chi^2$ is not multiplicity-free.
    In particular, $\chi$ is faithful on $G$.
\end{lemma}
\begin{proof}
    Recall that $\Aut(A_n) = S_n$ for all $n \geq 5$ with $n \neq 6$.
    Also, when $n = 6$, there are five almost simple groups with socle $A_6$: $A_6$, $S_6$, $\PGL_2(9)$, $M_{10}$, and $\Aut(A_6)$.
    It is well known that every complex irreducible representation of $S_n$ is realizable over $\QQ$.
    In particular, every restriction of an irreducible representation of $S_n$ to $A_n$ is also realizable over $\QQ$.

    Using \cite[Theorem~1.1]{Bessenrodt_Bowman_2017}, the tensor square of the irreducible character $\chi_{(n-2,2)}$ of $S_n$ is not multiplicity-free for $n \geq 7$.
    Also, for $n \geq 7$, the partition $(n-2,2)$ is not self-conjugate, so $\chi_{(n-2,2)}\!\downarrow_{A_n}$ is irreducible.
    So choosing $\chi = \chi_{(n-2,2)} \downarrow_{H}$ does the job for $n \geq 7$.
    
    For the remaining cases, the following table yields an irreducible rational representation $\chi$ of $H$ with its tensor square not being multiplicity-free as $\chi(1)^2 > S(H)$.
    Set $\alpha = \chi_{(5,1)} \downarrow_{A_6}$.
    \begin{center}
        \begin{tabular}{|c|c|c|c|c|}
            \hline
            $n$ & $H$ & $\chi$ & $\chi(1)$ & $S(H)$ \\
            \hline
            5 & $A_5$ & $\chi_{(3,2)} \downarrow_{A_5}$ & 5 & 16 \\
            5 & $S_5$ & $\chi_{(3,1,1)}$ & 6 & 26 \\
            6 & $A_6$ & $\chi_{(4,2)} \downarrow_{A_6}$  & 9 & 46 \\
            6 & $S_6$ & $\chi_{(4,2)} $ & 9 & 76 \\
            6 & $\PGL_2(9)$ & $\alpha \uparrow^{\PGL_2(9)}$ & 10 & 82 \\
            6 & $M_{10}$ & $\alpha \uparrow^{M_{10}}$ & 10 & 66 \\
            6 & $\Aut(A_6)$ & $\chi_{(4,1,1)} \uparrow_{S_6}^{\Aut(A_6)}$ & 20 & 112 \\
            \hline
        \end{tabular}
    \end{center}
    By Lemma~\ref{lemma:induction_from_rational_or_real}, the induced characters in the table are realizable over $\QQ$.
    Also, the irreducibility of the induced representations in the above table and the values of $S(H)$ can be obtained using ATLAS~\cite{Conway_Curtis_Norton_Parker_Wilson_ATLAS}.
    Since $H/G$ is abelian, $\chi$ is faithful on $G$ by Lemma~\ref{lemma:faithful_on_simple_normal_subgroup}.
    This completes the proof of the lemma.
\end{proof}
We consider now the case of sporadic simple groups.
\begin{lemma}\label{lemma:sporadic_group}
    Let $G$ be a sporadic simple group.
    Then for any almost simple group $H$ with $G \leq H \leq \Aut(G)$, there exists an irreducible character $\chi \in \Irr(H)$ realizable over $\mathbb{Q}$ which is faithful on $G$ such that $\chi^2$ is not multiplicity-free.
\end{lemma}
\begin{proof}
    Let $(H,j)$ stand for the $j$th character of the group $H$ in the GAP character table of $H$.
    Also, $|\Out(G)| \leq 2$ for all sporadic simple groups $G$.
    The following list of pairs $(H,j)$ gives irreducible characters $\chi\in \Irr(H)$ such that $\chi$ is rational-valued with $\chi(1)$  odd and $\chi(1)^2 > S(H)$, so that $\chi^2$ is not multiplicity-free by Lemma~\ref{lemma:existence_of_non_mf_characters}.
    The list is $(M_{11},9)$, $(M_{12},6)$, $(\Aut(M_{12}),5)$, $(M_{22},6)$, $(\Aut(M_{22}),11)$, $(M_{23},6)$, $(M_{24},8)$, $(J_1,6)$, $(J_2,13)$, $(\Aut(J_2),16)$, $(J_3,13)$, 
    $(\Aut(J_3),16)$, $(J_4,8)$, $(HS,8)$, $(\Aut(HS),12)$, $(McL,14)$, $(\Aut(McL),24)$, $(He,9)$, $(\Aut(He),8)$, $(Ru,8)$, $(Suz,10)$, $(\Aut(Suz),16)$, $(ON,12)$, $(\Aut(ON),14)$, $(Co_1,13)$, $(Co_2,16)$, $(Co_3,8)$, $(Fi_{22},8)$, $(\Aut(Fi_{22}),15)$, $(Fi_{23},11)$, $(Fi_{24}',9)$, $(\Aut(Fi_{24}'),17)$, $(HN,10)$, 
    $(\Aut(HN),13)$, $(Ly,10)$, $(Th,16)$, $(B,11)$, $(M,10)$.
    The realizability of these characters over $\QQ$ follows from Lemma~\ref{lemma:rational_odd_degree}.
    Since $H/G$ is abelian, $\chi$ is faithful on $G$ by Lemma~\ref{lemma:faithful_on_simple_normal_subgroup}.
    This completes the proof of the lemma.
\end{proof}
\begin{lemma}\label{lemma:tensor_square_of_A1q}
Let $G$ be an almost simple group with socle $A_1(q)$ for some $q = p^f \geq 4$.
Then there exists an irreducible character $\chi \in \Irr(G)$, which is faithful on $G$, with Frobenius--Schur indicator $+1$ such that $\chi^2$ is not multiplicity-free.
\end{lemma}
\begin{proof}
    The character tables of $\GL_2(q)$ and, for odd $q$, of $\SL_2(q)$ (hence that of $\PGL_2(q)$ and $\PSL_2(q)$) are well known and can be found in~\cite[Tables 11.2 and 12.1]{Digne_Michel_2020}.
    Since $A_1(4) \cong A_1(5) \cong A_5$, the cases for $q=4,5$ follow from Lemma~\ref{lemma:alternating_group}.
    Therefore, we may assume that $q \geq 7$.

    We use the well-known fact that every irreducible representation of $\PGL_2(q)$ is real-valued with Frobenius--Schur indicator $+1$.
    Indeed, from the character table of $\PGL_2(q)$, we obtain
    $S(\PGL_2(q)) = 
    \begin{cases}
    q^2 & \text{if $q$ is even,} \\
    q^2 + 1 & \text{if $q$ is odd.}    
    \end{cases}
    $
    This is precisely the number of solutions of $x^2 = 1$ in $\PGL_2(q)$.
    Now applying the Frobenius--Schur formula~\cite[Corollary 4.6]{Isaacs_I_Martin_book} yields that every $\chi \in \Irr(\PGL_2(q))$ has Frobenius--Schur indicator $+1$.

    Recall that $\Aut(A_1(q)) = \PGL_2(q) \rtimes C_f$, where $C_f = \langle F \rangle$ and $F$ is the Frobenius automorphism of $\FF_q$, which maps $x \mapsto x^p$ for all $x \in \FF_q$.
    Set $N = \PGL_2(q) \cap G$ and $d = |G:N|$.
    Since $|\PGL_2(q):\PSL_2(q)| \leq 2$ and $\PSL_2(q) \leq G$, $N = \PGL_2(q)$ or $\PSL_2(q)$.

    We start with the case when $N = \PGL_2(q)$.
    Using Lemma~\ref{lemma:induction_bound}, we have that $S(\PGL_2(q)) \leq S(G) \leq d \cdot S(\PGL_2(q))$.
    Suppose that $d=1$, equivalently, $G = \PGL_2(q)$.
    The character table of $\PGL_2(q)$ gives an irreducible character $\chi$ of degree $q+1$.
    By the previous observation, $\chi$ has Frobenius--Schur indicator $+1$.
    Since $S(G) \leq q^2+1 < (q+1)^2 = \chi(1)^2$, Lemma~\ref{lemma:existence_of_non_mf_characters} shows that $\chi^2$ is not multiplicity-free.
    Suppose that $d > 1$ and write $d = 2^a m$ with $m$ odd.
    Then putting $l=m$ in~\cite[Theorem 6.6]{White_character_degrees_2013} yields an irreducible character $\chi$ of $G$ of degree $d(q-1)$ which lies above an irreducible character $\psi$ of $\PGL_2(q)$ of degree $q-1$.
    Using Frobenius reciprocity, we have that $\psi \uparrow_{\PGL_2(q)}^G \geq \chi$.
    Comparing the degrees, we have that $\psi \uparrow_{\PGL_2(q)}^G = \chi$.
    Since $\psi$ has Frobenius--Schur indicator $+1$, Lemma~\ref{lemma:induction_from_rational_or_real} implies that $\chi$ has Frobenius--Schur indicator $+1$.
    Clearly, $S(G) \leq d \cdot S(\PGL_2(q))\leq d \cdot (q^2 + 1) < d^2 (q-1)^2 = \chi(1)^2$.
    Therefore, $\chi^2$ is not multiplicity-free by Lemma~\ref{lemma:existence_of_non_mf_characters}.

    Now suppose that $N = \PSL_2(q) < \PGL_2(q)$, so that $q$ is odd.
    Suppose that $d=1$, equivalently, $G = \PSL_2(q)$.
    From the character table of $\PSL_2(q)$, we see that $G$ has an irreducible representation $\chi$ of degree $q+1$.
    Since $q+1$ is the largest degree of an irreducible representation of $\PGL_2(q)$ and every irreducible representation of $\PSL_2(q)$ is a constituent of the restriction of an irreducible representation of $\PGL_2(q)$, we have that $\chi$ is simply a restriction of an irreducible representation of $\PGL_2(q)$ of degree $q+1$.
    Since $S(G) \leq S(\PGL_2(q)) \leq q^2 + 1 < (q+1)^2$, we have that $\chi^2$ is not multiplicity-free by Lemma~\ref{lemma:existence_of_non_mf_characters}.
    Since every irreducible representation of $\PGL_2(q)$ has Frobenius--Schur indicator $+1$, we have that $\chi$ also has Frobenius--Schur indicator $+1$.
    This yields the result for $d=1$.
    Now suppose that $d > 1$.
    Write $d = 2^a m$ with $m$ odd.
    Firstly, using~\cite[Lemma 4.5]{White_character_degrees_2013} and Frobenius reciprocity, we have that all irreducible characters of $N$ of degree $q-1$ have Frobenius--Schur indicator $+1$.
    Once again, putting $l=m$ in~\cite[Theorem 6.6]{White_character_degrees_2013} gives an irreducible character $\chi$ of $G$ of degree $d(q-1)$ which lies above an irreducible character $\psi$ of $\PSL_2(q)$ of degree $q-1$.
    Using Frobenius reciprocity and comparing the degrees, we have that $\psi \uparrow_{\PSL_2(q)}^G = \chi$.
    Since $\psi$ has Frobenius--Schur indicator $+1$, we have that $\chi$ also has Frobenius--Schur indicator $+1$ by Lemma~\ref{lemma:induction_from_rational_or_real}.
    Since $S(G) \leq d \cdot S(\PSL_2(q))\leq d \cdot (q^2 + 1) < d^2 (q-1)^2 = \chi(1)^2$, we have that $ \chi^2$ is not multiplicity-free by Lemma~\ref{lemma:existence_of_non_mf_characters}.

    Finally, the irreducible character $\chi$ we produced in each case of the proof always lies above some non-linear irreducible character of $N$ of degree $(q-1)$ or $(q+1)$.
    Hence, the irreducible character $\chi$ is faithful on $G$.
    This completes the proof of the lemma.
\end{proof}
\begin{remark}
    For almost simple groups with socle $A_1(q)$, there may not exist an irreducible representation $\chi$ of $G$, which is realizable over $\mathbb{Q}$, such that $\chi^2$ is not multiplicity-free.
    For example, when $G = \PGL_2(8)$, every irreducible representation of $G$ which is realizable over $\mathbb{Q}$ has a multiplicity-free tensor square.
\end{remark}
\begin{lemma}\label{lemma:existence_of_non_mf_characters_frob_+1}
    Let $G$ be an almost simple group.
    Then there exists an irreducible character $\chi \in \Irr(G)$ with Frobenius--Schur indicator $+1$ which is faithful on $G$ such that $\chi^2$ is not multiplicity-free.
    Furthermore, if $G$ is not an almost simple group with socle $A_1(q)$, then $\chi$ can be chosen to be realizable over $\mathbb{Q}$.
\end{lemma}
\begin{proof}
    Let $T$ be the socle of $G$.
    If $T$ equals to Tits group, sporadic simple groups, alternating groups, or simple groups of Lie type not equal to $A_1(q)$, Lemma~\ref{lemma:Tits_group}, Lemma~\ref{lemma:sporadic_group}, Lemma~\ref{lemma:alternating_group}, and Corollary~\ref{corollary:steinberg_tensor_square_almost_simple_not_A1}, respectively, yield an irreducible character $\chi$ of $G$ which is realizable over $\mathbb{Q}$ (hence has Frobenius--Schur indicator $+1$) and is faithful on $G$ such that $\chi^2$ is not multiplicity-free.
    Otherwise, $T = A_1(q)$ for some $q\geq 4$.
    In this case, Lemma~\ref{lemma:tensor_square_of_A1q} yields an irreducible character $\chi$ of $G$ which has Frobenius--Schur indicator $+1$ and is faithful on $G$ such that $\chi^2$ is not multiplicity-free.
\end{proof}
\begin{lemma}\label{lemma:wreath_obstruction}
    Let $G$ be a non-abelian simple group.
    Then for any subgroup $H$ of $\Aut(G) \wr S_k$ containing $G^{\times k}$, there exists an irreducible character $\chi \in \Irr(H)$ with Frobenius--Schur indicator $+1$ such that $\chi^2$ is not multiplicity-free.
    Furthermore, if $G$ is not equal to $A_1(q)$ for any $q$, then $\chi$ can be chosen to be realizable over $\mathbb{Q}$.
\end{lemma}
\begin{proof}
    The notation for elements of the wreath product follows~\cite[Chapter 4]{James_Kerber_book}.
    Denote the first copy of $G$ in $G^{\times k}$ by $R$, i.e., $R = \{(g,1,\ldots,1) \mid g \in G\}$.
    Now consider the subgroup $L = \{h \in H \mid h^{-1} r h \in R~ \forall r \in R\}.$
    A simple computation yields that $L = \{((g_1,g_2,\ldots,g_k):\sigma) \in H \mid \sigma(1) = 1\}$. 
    Indeed, for any $((g_1,g_2,\ldots,g_k):\sigma) \in L$ and $r = (g,1,\ldots,1) \in R$, we have that
    \begin{align*}
        ((g_1,g_2,\ldots,g_k):\sigma)^{-1} (g,1,\ldots,1) ((g_1,g_2,\ldots,g_k):\sigma) 
        &= \sigma^{-1} (g_1^{-1} g g_1, 1,\ldots,1) \sigma.
    \end{align*}
    Since conjugation by $\sigma$ permutes the coordinates, this element lies in $R$ for every $g \in G$ if and only if $\sigma(1) = 1$.
    Since $G^{\times k} \subseteq H$ and $G^{\times k}$ normalizes $R$, we have that $G^{\times k} \subseteq L$.
    Clearly, every element of $L$ induces an automorphism of $G$ by conjugation.
    Thus, we get a group homomorphism $\pi: L \to \Aut(G)$.
    Since $G^k \subseteq L$ and $\pi(R) = \Inn(G) \cong G$, we have $G \leq \pi(L)$.
    Therefore, $\pi(L)$ is an almost simple group.

    Put $K = \pi(L)$.
    By Lemma~\ref{lemma:existence_of_non_mf_characters_frob_+1}, there exist irreducible characters $\chi, \psi \in \Irr(K)$ such that $\chi$ has Frobenius--Schur indicator $+1$, $\chi$ is faithful on $G$, and $\langle \chi^2, \psi \rangle_K > 1$.
    Using $\pi$, we inflate $\chi$ and $\psi$ to irreducible characters $\widetilde{\chi}, \widetilde{\psi} \in \Irr(L)$.
    Then $\langle \widetilde{\chi}^2,\widetilde{\psi}\rangle_L=\langle {\chi}^2,{\psi}\rangle_K>1.$
    Since the representation space of $\widetilde{\chi}$ is the same as that of $\chi$, we have that $\widetilde{\chi}$ also has Frobenius--Schur indicator $+1$.
    If $\chi$ is realizable over $\mathbb{Q}$, then so is $\widetilde{\chi}$.

    If $H = L$, then we are done.
    Otherwise, we claim that $\widetilde{\chi} \uparrow_L^H$ is irreducible.
    Using Mackey's irreducibility criterion~\cite[Theorem 8.3.6]{Steinberg_representation_theory}, it is equivalent to show that $\langle \widetilde{\chi}^h \downarrow^{hLh^{-1}}_{L \cap \, (h L h^{-1})}, \widetilde{\chi} \downarrow^{L}_{L \cap \, (h L h^{-1})} \rangle_{L \cap \, (h L h^{-1})} = 0$ for all $h \in H\setminus L$.
    Since $G^{\times k} \trianglelefteq H$ and $G^{\times k} \leq L$, we have that $G^{\times k} \leq hLh^{-1}$.
    In particular, $R \leq (L \, \cap \, (h L h^{-1}))$.
    Therefore, it suffices to show that $\langle \widetilde{\chi} \downarrow^{L}_{R}, \widetilde{\chi}^h \downarrow^{hLh^{-1}}_{R} \rangle_{R} = 0$ for all $h \in H\setminus L$, where $\widetilde{\chi}^h(x) = \widetilde{\chi}(h^{-1}xh)$ for $x \in hLh^{-1}$.
    
    Notice that every element $h=((h_1,h_2,\ldots,h_k) : \sigma) \in H\setminus L$ satisfies $\sigma(1) \neq 1$.
    Since 
    $$h^{-1} (g,1,\ldots,1;1) h = (1,\ldots,h_1^{-1} g h_1,\ldots,1;1),$$
    where $h_1^{-1}g h_1$ appears in the $\sigma^{-1}(1)$-th position and $\sigma^{-1}(1) \neq 1$, this element centralizes $R$ and so lies in $\ker(\pi)$. Hence, $\widetilde{\chi}^h((g,1,\ldots,1;1)) = \widetilde{\chi}((1,\ldots,h_1^{-1} g h_1,\ldots,1;1)) = \chi(1)$ for all $h \in H\setminus L$ and $g \in G$.
    Therefore, $\widetilde{\chi}^h \downarrow^{hLh^{-1}}_{R} = \chi(1) \cdot \mathds{1}_R$.
    Thus, $R$ acts trivially on $\widetilde{\chi}^h$.
    On the other hand, $\widetilde{\chi} \downarrow^{L}_{R} = \chi \downarrow^{K}_{G}$.

    Since $G \trianglelefteq K$, Clifford's theorem gives $\chi \downarrow^{K}_{G} = e \sum_{i=1}^{t} \eta^{g_i}$, where $\eta \in \Irr(G)$, $e \geq 1$, and $\eta^{g_1},\ldots,\eta^{g_t}$ are the distinct $K$-conjugates of $\eta$.
    Since $\chi$ is faithful on $G$, $\eta$ is non-trivial, and so are all its conjugates.
    Therefore, $\langle \widetilde{\chi} \downarrow^{L}_{R}, \widetilde{\chi}^h \downarrow^{hLh^{-1}}_{R} \rangle_{R} = 0$ for all $h \in H\setminus L$.
    Thus, $\widetilde{\chi}\uparrow_L^H$ is irreducible.
    Since $\widetilde{\chi}$ is realizable over $\RR$, so is $\widetilde{\chi} \uparrow_L^H$ by Lemma~\ref{lemma:induction_from_rational_or_real}, and hence it has Frobenius--Schur indicator $+1$.

    Now let $\phi$ be an irreducible constituent of $\widetilde{\psi} \uparrow_L^H$.
    Then
    \begin{align*}
        \langle \widetilde{\chi} \uparrow_L^H \cdot \, \widetilde{\chi} \uparrow_L^H, \phi \rangle_H
        = \langle \widetilde{\chi} \uparrow_L^H , \phi \cdot \, \widetilde{\chi} \uparrow_L^H\rangle_H 
        = \langle \widetilde{\chi} , (\phi \cdot \, \widetilde{\chi} \uparrow_L^H) \downarrow_L^H\rangle_L
        \geq \langle \widetilde{\chi}, \widetilde{\psi} \cdot \, \widetilde{\chi} \rangle_L
        = \langle \widetilde{\chi}^2, \widetilde{\psi} \rangle_L
        > 1,
    \end{align*}
    where we have used Frobenius reciprocity and the fact that $\widetilde{\chi} $ is real-valued.
    
    For the latter statement of the lemma, by Lemma~\ref{lemma:existence_of_non_mf_characters_frob_+1}, we may assume that $\chi$ is realizable over $\mathbb{Q}$.
    Both $\tilde \chi$ and $\tilde{\chi} \uparrow_L^H$ are therefore realizable over $\QQ$.
    The proof of the former statement yields that the tensor square of $\widetilde{\chi} \uparrow_L^H$ is not multiplicity free.
    This completes the proof.
\end{proof}

\section{Proofs of Theorems~\ref{thm:main1} and~\ref{thm:main2}}

\begin{proof}[Proof of Theorem~\ref{thm:main2}]

If $G$ is solvable, then there is nothing to prove.
Therefore, we may assume that $G$ is non-solvable.
Thus, there exists a non-abelian composition factor $T$ of $G$.

Let the following be a chief series (see~\cite[Definition 15.13]{Humphreys_group_theory}) of $G$:
\begin{displaymath}
    1 = N_0 \triangleleft N_1 \triangleleft \cdots \triangleleft N_r = G,
\end{displaymath}
where each $N_i \trianglelefteq G$ and $N_i/N_{i-1}$ is a minimal normal subgroup of $G/N_{i-1}$.
Refining the chief series of $G$ to a composition series of $G$, the Jordan-H\"older theorem implies that there exists $i$ such that $N_{i-1} = A_0 \triangleleft A_1 \triangleleft \cdots \triangleleft A_m = N_i$ is a composition series of $N_i/N_{i-1}$, and $A_j/A_{j-1} \cong T$ for some $j$.
Since $N_i/N_{i-1}$ is a minimal normal subgroup of $G/N_{i-1}$, $N_i/N_{i-1}$ is characteristically simple.
Applying \cite[Proposition 16.11]{Humphreys_group_theory} gives $N_i/N_{i-1} \cong T^k$ for some $k$.
Since $N_i/N_{i-1} \trianglelefteq G/N_{i-1}$, the conjugation action of $G/N_{i-1}$ on $N_i/N_{i-1}$ induces a homomorphism 
\begin{displaymath}
    \phi : G/N_{i-1} \to \Aut(N_i/N_{i-1}) \cong \Aut(T) \wr S_k.
\end{displaymath} 
Since $N_i/N_{i-1} \cong T^k$ and $\phi(T^k) = \Inn(T)^{\times k} \cong T^k$, we have that $\phi(G/N_{i-1})$ contains $T^{\times k}$.
Combining with the canonical homomorphism from $G$ to $G/N_{i-1}$, we have a homomorphism $\psi : G \to \Aut(T) \wr S_k$ such that $\psi(G)$ contains $T^{\times k}$.

Applying Lemma~\ref{lemma:wreath_obstruction} to $\psi(G)$,
we obtain an irreducible character $\chi$ of $\psi(G)$ having Frobenius--Schur indicator $+1$ such that $\chi^2$ is not multiplicity-free.
Inflating $\chi$ along $\psi$, we obtain an irreducible character of $G$ with the same properties.
This completes the proof of the theorem.
\end{proof}

\begin{proof}[Proof of Theorem~\ref{thm:main1}]
For the first assertion, there is nothing to prove if every non-abelian composition factor of $G$ is isomorphic to $A_1(q)$ for some prime power $q\geq 4$.
Therefore, we may assume that $G$ has a non-abelian composition factor $T$ not isomorphic to $A_1(q)$ for any $q$.
Then proceeding as in the proof of Theorem~\ref{thm:main2}, we have a homomorphism $\psi : G \to \Aut(T) \wr S_k$ such that $\psi(G)$ contains $T^{\times k}$.
Since $T$ is not isomorphic to $A_1(q)$ for any $q$,
applying Lemma~\ref{lemma:wreath_obstruction} to $\psi(G)$ and inflating to $G$ yields an irreducible character of $G$ realizable over $\mathbb{Q}$ whose tensor square is not multiplicity-free, a contradiction.

For the latter statement of the theorem, by the former statement we may assume that $G = \PSL_2(q)$ for some $q = p^f \geq 4$.
From the character table of $\PSL_2(q)$, we obtain that 
$S(G) = 
\begin{cases}
    q^2 & \text{if $q$ is even,} \\
    \frac{q^2 + q + 2}{2} & \text{if } q \equiv 1 \pmod{4}, \\
    \frac{q^2 + q}{2} & \text{if } q \equiv 3 \pmod{4}.   
\end{cases}
$

Thus, for $q$ odd, we have $\St(1)^2 = q^2 > S(G)$, where $\St$ is the Steinberg character of $G$.
Hence, we obtain that $\St^2$ is not multiplicity-free by Lemma~\ref{lemma:existence_of_non_mf_characters}.

Now suppose that $q$ is even.
Then $\St(1)^2 = q^2 = S(G)$.
By~\cite[Theorem 1.2]{Heide_Saxl_Tiep_Zalesski_2013}, $\St^2$ contains every irreducible character of $G$ as a constituent.
Since $S(G) = \St(1)^2$, we have that $\St^2 = \sum_{\chi \in \Irr(G)} \chi$, in particular, $\St^2$ is multiplicity-free.
From the character table of $\PSL_2(q)$, one can easily obtain (see~\cite[Proposition 3.1(2)]{Kaur_Panja_rational}) that there exists only one other non-linear irreducible character $\chi$ of $G$ which is rational-valued, and $\chi(1) = q+(-1)^f$.
Since $q$ is even, we have $\chi(1)$ odd and therefore, such a character is realizable over $\mathbb{Q}$ by Lemma~\ref{lemma:rational_odd_degree}.

If $f$ is even, then $\chi(1)^2 = (q+1)^2 > S(G)$, hence $\chi^2$ is not multiplicity-free by Lemma~\ref{lemma:existence_of_non_mf_characters}.
Otherwise, if $f$ is odd, then $\chi(1)= q-1$.
Comparing the character values from the character table of $\PSL_2(q)$, we see that $\chi^2 = \St^2 - \St - \chi$.
Since $\St^2$ is the sum of all irreducible characters of $G$ by the previous paragraph, we have that $\chi^2$ is multiplicity-free.
This completes the proof of the theorem.
\end{proof}

\section{Multiplicity-free Solvable Groups}
\label{sec:solvable}
In this section, we prove Theorems~\ref{thm:odd_order} and~\ref{thm:main_solvable}, which we restate below.
\begin{theorem}
    Let $G$ be a group of odd order and $\chi \in \Irr(G)$.
    Then $\chi^2$ is multiplicity-free if and only if $\chi(1) = 1$.
\end{theorem}
\begin{proof}
    Recall that $\chi^2 = \Sym^2(\chi) + \bigwedge^2(\chi)$, where $\Sym^2(\chi)(g) = \frac{1}{2}(\chi(g)^2 + \chi(g^2))$ and $\bigwedge^2(\chi)(g) = \frac{1}{2}(\chi(g)^2 - \chi(g^2))$ for all $g \in G$, are the characters of the symmetric and exterior squares of $\chi$, respectively.
    Define $\chi^{(2)}(g) = \chi(g^2)$ for all $g \in G$.
    Let $\zeta_{|G|}$ denote a primitive $|G|$th root of unity.
    Since $|G|$ is odd, the map $\zeta_{|G|} \mapsto \zeta_{|G|}^2$
    defines a field automorphism $\sigma$ of $\mathbb{Q}(\zeta_{|G|})$.
    Therefore, $\chi^{(2)} = \chi^\sigma$ is an irreducible character of $G$ (see \cite[Ex 4.5]{Isaacs_I_Martin_book}).
    Hence, the equation $\chi^2 = \chi^{\sigma} + 2 \bigwedge^2(\chi)$ holds.
    Thus, every irreducible constituent of $\bigwedge^2(\chi)$ is a constituent of $\chi^2$ with multiplicity greater than $1$.
    If $\chi(1) > 1$, then $\bigwedge^2(\chi)(1) = \binom{\chi(1)}{2} > 0$.
    Therefore, $\chi^2$ is not multiplicity-free.
    The converse is obvious.
    This completes the proof of the theorem.
\end{proof}

We recall the following useful lemma.
\begin{lemma}\cite[Lemma 5.4]{GANGULY2026}\label{lemma:SvN}
Let $G$ be a non-abelian group whose center $Z$ contains the commutator subgroup $[G,G]$.
Let $\chi : Z \to \CC^*$ be a linear character that is faithful on $[G,G]$.
Then there exists a unique irreducible character of $G$ whose restriction to $Z$ is $\chi$-isotypic, and its degree is $\sqrt{|G/Z|}$.
\end{lemma}
As a consequence, we have the following corollary.
\begin{corollary}\label{corollary:SvN}
Let $G$ be a nilpotent group of class $2$, and let $\chi : Z(G) \to \CC^*$
be a linear character that is faithful on $[G,G]$. Then there exists a unique irreducible character
of $G$ whose restriction to $Z(G)$ is $\chi$-isotypic, and its degree is $\sqrt{|G/Z(G)|}$.
\end{corollary}
\begin{proof}
    Since $G$ is nilpotent of class $2$, we have that $[G,G] \leq Z(G)$.
    Hence, the result follows from Lemma~\ref{lemma:SvN}.
\end{proof}

Using Corollary~\ref{corollary:SvN}, we analyze when a $2$-group of nilpotency class $2$ is ASR.

\begin{lemma}\label{lem:2_rank_necessary}
Let $G$ be a $2$-group of nilpotency class $2$.
Then $G$ is ASR if and only if $[G,G]$ is elementary abelian.
Furthermore, if $[G,G] \cong C_2$, then $G$ is MF.
\end{lemma}
\begin{proof}
Suppose that $[G,G]$ is elementary abelian.
Then the tensor square of every irreducible character of $[G,G]$ is trivial.
Let $\chi \in \Irr(G)$ with central character $\psi$, so that $\chi|_{Z(G)} = \chi(1) \psi$.
Since $\psi^2 \downarrow_{[G,G]} = \mathds{1}_{[G,G]}$, we have that $\chi^2|_{[G,G]} =\chi(1)^2 \cdot \mathds{1}_{[G,G]}$.
Thus, $[G,G]$ is contained in the kernel of $\chi^2$.
Therefore, every irreducible constituent $\lambda$ of $\chi^2$ is one-dimensional, and $\langle \chi^2, \lambda \rangle = \langle \chi, \lambda \bar\chi \rangle \leq 1$ since $\chi$ and $\lambda \bar\chi$ are irreducible.
Hence, $\chi^2$ is multiplicity-free.
This proves the \emph{if} direction of the lemma.

Conversely, suppose that $[G,G]$ is not elementary abelian.
Then, we can find a normal subgroup $N$ of $G$ such that $[G/N,G/N] \cong C_4$.
Therefore, we replace $G$ by $G/N$ and assume that $[G,G] \cong C_4$.
Fix a generator $g$ of $[G,G]$, and define characters $\psi_j$ of $[G,G]$ by
$\psi_j(g) = e^{2\pi i j/4}$ for $j = 1, 2$.
Note that $\psi_1$ is faithful and $\psi_2$ is nontrivial.
Extend $\psi_1$ to a central character $\chi_1$ of $G$; by Corollary~\ref{corollary:SvN}, there is a unique irreducible representation $U_1$ with central character $\chi_1$, of degree $\sqrt{|G/Z(G)|}$.

We extend $\psi_2$ to a central character of $G$ with $\chi_2:= \chi_1^2$.
Put $K = \ker(\chi_2|_{[G,G]})$ and $H = G/K$, so that $[H,H] = [G,G]/K \cong C_2$.
The character $\chi_2$ induces a linear character of $Z(G)/K \leq Z(H)$ that is faithful on $[H,H]$; extend it to a linear character of $Z(H)$.
By Corollary~\ref{corollary:SvN}, there is an irreducible representation $U_2$ of $H$ with this central character, of degree $t = \sqrt{|H/Z(H)|} > 1$.
We regard $U_2$ as a representation of $G$ by inflation and its central character is $\chi_2$.

Now consider $U_1^* \otimes U_2$, which has central character $\bar\chi_1\chi_2 = \chi_1^{-1} \chi_1^2 = \chi_1$, where $U_1^*$ is the dual representation of $U_1$.
Hence, by Corollary~\ref{corollary:SvN}, $U_1^* \otimes U_2 \cong U_{1}^{\oplus t}$.
Thus, $\langle U_1^{\otimes 2}, U_2 \rangle = \langle U_1, U_1^* \otimes U_2 \rangle = t > 1$.
This completes the proof of the first assertion of the lemma.

For the latter statement, if $[G,G] \cong C_2$, then for any central character $\psi$ of $G$, we have that $\psi \downarrow_{[G,G]}$ is either trivial or $\delta$, where $\delta$ is the unique nontrivial character of $[G,G]$.
Thus, for any two irreducible characters $\chi_1, \chi_2$ of $G$ with central characters $\psi_1, \psi_2$, where both $\psi_1$ and $\psi_2$ are nontrivial on $[G,G]$, we have that $\psi_1 \psi_2$ is trivial on $[G,G]$.
Hence, $[G,G]$ is contained in the kernel of $\chi_1 \chi_2$.
Therefore, every irreducible constituent of $\chi_1 \chi_2$ is one-dimensional.
Since tensor product of any linear representation with any irreducible representation is irreducible, Schur's first orthogonality relations implies that $\langle \chi_1\chi_2, \lambda \rangle = \langle \chi_1 , \bar{\chi}_2 \lambda \rangle \leq 1$, and hence $\chi_1 \chi_2$ is multiplicity-free.
This completes the proof of the lemma.
\end{proof}


\begin{theorem}\label{theorem:necessary_condition}
Let $G$ be a non-abelian $2$-group that is ASR.
Then each factor of the lower central series of $G$ except $G/G'$ is elementary abelian.
\end{theorem}
\begin{proof}
    Let $G$ be a $2$-group.
    Set $G^0 = G$ and $G^{i+1} = [G,G^i]$ for all $i \geq 0$.
    We prove the theorem by induction on $|G|$.
    If $G$ has nilpotency class $2$, then the result follows from Lemma~\ref{lem:2_rank_necessary}.
    Suppose that $G$ has nilpotency class $c \geq 3$.
    Then $G/G^{c-1}$ is a $2$-group of nilpotency class $c-1$ and is ASR, so by induction, all factors of the lower central series of $G/G^{c-1}$ except the first one $G/G'$ are elementary abelian.
    This implies that all factors of the lower central series of $G$ except the first $G/G'$ and last non-trivial one $G^{c-1}$ are elementary abelian.

    It suffices to show that $G^{c-1}$ is elementary abelian.
    Observe that $G^{c-1}$ is contained in the center of $G$ as the next term $G^c = [G,G^{c-1}]$ is trivial.
    Now for $g \in G^{c-2}$, we have $g^2 \in G^{c-1} $, since $G^{c-2}/G^{c-1}$ is elementary abelian, and hence $g^2$ is a central element of $G$.
    At the same time, $[g,h] \in G^{c-1}$ is central for all $h \in G$.
    Now a simple calculation yields that $[g^2,h] = [g,h]^2$ for all $h \in G$.
    Indeed, $[g^2,h] = g^{2}hg^{-2}h^{-1} = g [g,h] h g^{-1} h^{-1}  = [g,h]^2$.
    Since $g^2$ is central, we have $[g^2,h] = 1$, so $[g,h]^2 = 1$ for all $h \in G$.
    Since $G^{c-1}$ is generated by commutators $[g,h]$ with $g \in G^{c-2}$ and $h \in G$, it follows that $G^{c-1}$ is elementary abelian.
\end{proof}
\begin{remark}
The converse of the above theorem is not true in general.
For example, the group $G = \operatorname{Hol} (C_8) = C_8 \rtimes (C_2 \times C_2) = \texttt{SmallGroup}(32,43)$ has nilpotency class $3$ with $G/G' \cong C_2^{\times 3}$, $G'/[G,G'] \cong C_2$, and $[G,G'] \cong C_2$, but the tensor square of the unique irreducible character of degree $4$ is not multiplicity-free.
\end{remark}
\subsection*{Acknowledgements}
I used ChatGPT (OpenAI) to help simplify some proofs and identify relevant literature.
I thank Dipendra Prasad for many helpful discussions and for suggesting the idea behind the proof of Theorem~\ref{theorem:steinberg_tensor_product}.
I am also grateful to Amritanshu Prasad for many fruitful conversations and for his continued support and encouragement.
This work is supported by an ANRF National Postdoctoral Fellowship (PDF/2025/003158).

\bibliographystyle{alpha}
\bibliography{refs}

@book {Conway_Curtis_Norton_Parker_Wilson_ATLAS,
    AUTHOR = {Conway, J. H. and Curtis, R. T. and Norton, S. P. and Parker,
              R. A. and Wilson, R. A.},
     TITLE = {{$\Bbb{ATLAS}$} of finite groups},
      NOTE = {Maximal subgroups and ordinary characters for simple groups,
              With computational assistance from J. G. Thackray},
 PUBLISHER = {Oxford University Press, Eynsham},
      YEAR = {1985},
     PAGES = {xxxiv+252},
      ISBN = {0-19-853199-0},
   MRCLASS = {20D05 (20-02)},
  MRNUMBER = {827219},
MRREVIEWER = {R.\ L.\ Griess},
}

@book{Digne_Michel_2020, 
place={Cambridge}, 
edition={2}, 
series={London Mathematical Society Student Texts}, 
title={Representations of Finite Groups of Lie Type}, 
publisher={Cambridge University Press}, 
author={Digne, François and Michel, Jean}, 
year={2020}, 
collection={London Mathematical Society Student Texts}}

@article {Heide_Saxl_Tiep_Zalesski_2013,
    AUTHOR = {Heide, Gerhard and Saxl, Jan and Tiep, Pham Huu and Zalesski,
              Alexandre E.},
     TITLE = {Conjugacy action, induced representations and the {S}teinberg
              square for simple groups of {L}ie type},
   JOURNAL = {Proc. Lond. Math. Soc. (3)},
  FJOURNAL = {Proceedings of the London Mathematical Society. Third Series},
    VOLUME = {106},
      YEAR = {2013},
    NUMBER = {4},
     PAGES = {908--930},
      ISSN = {0024-6115,1460-244X},
   MRCLASS = {20D06 (20C33)},
  MRNUMBER = {3056296},
MRREVIEWER = {Hung\ Ngoc\ Nguyen},
       DOI = {10.1112/plms/pds062},
       URL = {https://doi.org/10.1112/plms/pds062},
}

@article {Bessenrodt_Bowman_2017,
    AUTHOR = {Bessenrodt, Christine and Bowman, Christopher},
     TITLE = {Multiplicity-free {K}ronecker products of characters of the
              symmetric groups},
   JOURNAL = {Adv. Math.},
  FJOURNAL = {Advances in Mathematics},
    VOLUME = {322},
      YEAR = {2017},
     PAGES = {473--529},
      ISSN = {0001-8708,1090-2082},
   MRCLASS = {20C15},
  MRNUMBER = {3720803},
MRREVIEWER = {Hesam\ Sharifi},
       DOI = {10.1016/j.aim.2017.10.009},
       URL = {https://doi.org/10.1016/j.aim.2017.10.009},
}

@article {Mackey_multiplicity_free_1958,
    AUTHOR = {Mackey, George W.},
     TITLE = {Multiplicity free representations of finite groups},
   JOURNAL = {Pacific J. Math.},
  FJOURNAL = {Pacific Journal of Mathematics},
    VOLUME = {8},
      YEAR = {1958},
     PAGES = {503--510},
      ISSN = {0030-8730,1945-5844},
   MRCLASS = {20.00},
  MRNUMBER = {100035},
MRREVIEWER = {T.\ Nakayama},
       URL = {http://projecteuclid.org/euclid.pjm/1103039895},
}

@article {Wigner_residually_simple_1941,
    AUTHOR = {Wigner, Eugene P.},
     TITLE = {On representations of certain finite groups},
   JOURNAL = {Amer. J. Math.},
  FJOURNAL = {American Journal of Mathematics},
    VOLUME = {63},
      YEAR = {1941},
     PAGES = {57--63},
      ISSN = {0002-9327,1080-6377},
   MRCLASS = {20.0X},
  MRNUMBER = {3417},
MRREVIEWER = {G.\ de B. Robinson},
       DOI = {10.2307/2371276},
       URL = {https://doi.org/10.2307/2371276},
}

@article {Kazarin_Chankov_2010,
    AUTHOR = {Kazarin, L. S. and Chankov, E. I.},
     TITLE = {Finite simply reducible groups are solvable},
   JOURNAL = {Mat. Sb.},
  FJOURNAL = {Matematicheski\u i\ Sbornik},
    VOLUME = {201},
      YEAR = {2010},
    NUMBER = {5},
     PAGES = {27--40},
      ISSN = {0368-8666,2305-2783},
   MRCLASS = {20D15 (20D10)},
  MRNUMBER = {2681112},
MRREVIEWER = {Francesco\ G.\ Russo},
       DOI = {10.1070/SM2010v201n05ABEH004087},
       URL = {https://doi.org/10.1070/SM2010v201n05ABEH004087},
}

@article{GANGULY2026,
title = {Kronecker Coefficients and Simultaneous Conjugacy Classes},
journal = {Journal of Algebra},
year = {2026},
issn = {0021-8693},
doi = {https://doi.org/10.1016/j.jalgebra.2026.10.004},
url = {https://www.sciencedirect.com/science/article/pii/S0021869326005399},
author = {Jyotirmoy Ganguly and Digjoy Paul and Amritanshu Prasad and K.N. Raghavan and Velmurugan S},
}

@book {Kourovka_notebook,
     TITLE = {The {K}ourovka notebook},
    EDITOR = {Khukhro, E. I. and Mazurov, V. D.},
   EDITION = {Nineteenth},
      NOTE = {Unsolved problems in group theory,
              March 2019 update},
 PUBLISHER = {Sobolev Institute of Mathematics. Russian Academy of Sciences.
              Siberian Branch, Novosibirsk},
      YEAR = {2018},
     PAGES = {248},
   MRCLASS = {20-02 (00A07)},
  MRNUMBER = {3981599},
}

@article {Kazarin_Yanishevskii_2007,
    AUTHOR = {Kazarin, L. S. and Yanishevski\u i, V. V.},
     TITLE = {On finite simply reducible groups},
   JOURNAL = {Algebra i Analiz},
  FJOURNAL = {Rossi\u iskaya Akademiya Nauk. Algebra i Analiz},
    VOLUME = {19},
      YEAR = {2007},
    NUMBER = {6},
     PAGES = {86--116},
      ISSN = {0234-0852},
   MRCLASS = {20D10},
  MRNUMBER = {2411640},
MRREVIEWER = {Sergey\ P.\ Strunkov},
       DOI = {10.1090/S1061-0022-08-01028-5},
       URL = {https://doi.org/10.1090/S1061-0022-08-01028-5},
}

@book {Carter_1985,
    AUTHOR = {Carter, Roger W.},
     TITLE = {Finite groups of {L}ie type},
    SERIES = {Pure and Applied Mathematics (New York)},
      NOTE = {Conjugacy classes and complex characters,
              A Wiley-Interscience Publication},
 PUBLISHER = {John Wiley \& Sons, Inc., New York},
      YEAR = {1985},
     PAGES = {xii+544},
      ISBN = {0-471-90554-2},
   MRCLASS = {20G40 (20-02 20C15)},
  MRNUMBER = {794307},
MRREVIEWER = {David\ B.\ Surowski},
}

@incollection {Feit_extending_steinberg_1993,
    AUTHOR = {Feit, Walter},
     TITLE = {Extending {S}teinberg characters},
 BOOKTITLE = {Linear algebraic groups and their representations ({L}os
              {A}ngeles, {CA}, 1992)},
    SERIES = {Contemp. Math.},
    VOLUME = {153},
     PAGES = {1--9},
 PUBLISHER = {Amer. Math. Soc., Providence, RI},
      YEAR = {1993},
      ISBN = {0-8218-5161-6},
   MRCLASS = {20C15 (20C33)},
  MRNUMBER = {1247494},
MRREVIEWER = {Wolfgang\ Lempken},
       DOI = {10.1090/conm/153/01303},
       URL = {https://doi.org/10.1090/conm/153/01303},
}

@article {White_character_degrees_2013,
    AUTHOR = {White, Donald L.},
     TITLE = {Character degrees of extensions of {${\rm PSL}_2(q)$} and
              {${\rm SL}_2(q)$}},
   JOURNAL = {J. Group Theory},
  FJOURNAL = {Journal of Group Theory},
    VOLUME = {16},
      YEAR = {2013},
    NUMBER = {1},
     PAGES = {1--33},
      ISSN = {1433-5883,1435-4446},
   MRCLASS = {20F55 (20E45 20G25)},
  MRNUMBER = {3008309},
MRREVIEWER = {Jean\ Michel},
       DOI = {10.1515/jgt-2012-0026},
       URL = {https://doi.org/10.1515/jgt-2012-0026},
}

@book {Isaacs_I_Martin_book,
    AUTHOR = {Isaacs, I. Martin},
     TITLE = {Character theory of finite groups},
      NOTE = {Corrected reprint of the 1976 original [Academic Press, New
              York; MR0460423]},
 PUBLISHER = {AMS Chelsea Publishing, Providence, RI},
      YEAR = {2006},
     PAGES = {xii+310},
      ISBN = {978-0-8218-4229-4; 0-8218-4229-3},
   MRCLASS = {20-02 (20C05 20C15 20C20 20C25)},
  MRNUMBER = {2270898},
       DOI = {10.1090/chel/359},
       URL = {https://doi.org/10.1090/chel/359},
}

@book {James_Kerber_book,
    AUTHOR = {James, Gordon and Kerber, Adalbert},
     TITLE = {The representation theory of the symmetric group},
    SERIES = {Encyclopedia of Mathematics and its Applications},
    VOLUME = {16},
      NOTE = {With a foreword by P. M. Cohn,
              With an introduction by Gilbert de B. Robinson},
 PUBLISHER = {Addison-Wesley Publishing Co., Reading, MA},
      YEAR = {1981},
     PAGES = {xxviii+510},
      ISBN = {0-201-13515-9},
   MRCLASS = {20-02 (20C30)},
  MRNUMBER = {644144},
MRREVIEWER = {A.\ O.\ Morris},
}

@book {Steinberg_representation_theory,
    AUTHOR = {Steinberg, Benjamin},
     TITLE = {Representation theory of finite groups},
    SERIES = {Universitext},
      NOTE = {An introductory approach},
 PUBLISHER = {Springer, New York},
      YEAR = {2012},
     PAGES = {xiv+157},
      ISBN = {978-1-4614-0775-1},
   MRCLASS = {20C15 (20-01)},
  MRNUMBER = {2867444},
MRREVIEWER = {Jamshid\ Moori},
       DOI = {10.1007/978-1-4614-0776-8},
       URL = {https://doi.org/10.1007/978-1-4614-0776-8},
}

@book {Humphreys_group_theory,
    AUTHOR = {Humphreys, John F.},
     TITLE = {A course in group theory},
    SERIES = {Oxford Science Publications},
 PUBLISHER = {The Clarendon Press, Oxford University Press, New York},
      YEAR = {1996},
     PAGES = {xii+279},
      ISBN = {0-19-853453-1; 0-19-853459-0},
   MRCLASS = {20-01},
  MRNUMBER = {1420410},
MRREVIEWER = {Ronald\ Solomon},
}

@article{Kazarin_Chankov_2009_odd_order,
  author  = {Kazarin, L. S. and Chankov, E. I.},
  title   = {A commutativity criterion for a group of odd order},
  journal = {Model. Anal. Inform. Sist.},
  volume  = {16},
  number  = {2},
  year    = {2009},
  pages   = {103--108},
  url     = {https://www.mathnet.ru/eng/mais56}
}

@misc{Kaur_Panja_rational,
      title={Rational conjugacy classes and rational characters for some finite simple groups}, 
      author={Kaur, Dilpreet and Panja, Saikat},
      year=2025,
      note ={\url{arXiv:2503.20452}},
      archivePrefix={arXiv},
      primaryClass={math.GR}
}

@misc{GAP-CTBL,
  author       = {Thomas Breuer},
  title        = {{The GAP Character Table Library}},
  howpublished = {\url{https://www.math.rwth-aachen.de/homes/Thomas.Breuer/ctbllib/index.html}},
  year         = {2025}
}

@misc{GAP,
  key          = {GAP},
  title        = {{The GAP Group, GAP---Groups, Algorithms, and Programming, Version 4.12.2, Software}},
  howpublished = {\url{https://www.gap-system.org}},
  year         = {2022}
}

\end{document}